\documentclass[11pt]{amsart}
\usepackage[T1]{fontenc}
\usepackage{lmodern}
\usepackage{amsmath,amssymb,amsthm}
\usepackage[margin=1.1in]{geometry}
\usepackage{microtype}
\usepackage{needspace}
\usepackage[colorlinks=true,citecolor=green,urlcolor=blue,linkcolor=black]{hyperref}
\hypersetup{pdftitle={Partial action realizations of Deaconu-Renault groupoids associated with closed local homeomorphisms}}
\newtheorem{theorem}{Theorem}[section]
\newtheorem{proposition}[theorem]{Proposition}
\newtheorem{lemma}[theorem]{Lemma}
\newtheorem{corollary}[theorem]{Corollary}
\theoremstyle{definition}
\newtheorem{definition}[theorem]{Definition}
\newtheorem{example}[theorem]{Example}
\theoremstyle{remark}
\newtheorem{remark}[theorem]{Remark}
\numberwithin{equation}{section}
\newcommand{\N}{\mathbb N_0}
\newcommand{\Z}{\mathbb Z}

\newcommand{\FF}{\mathbb F}
\newcommand{\id}{\operatorname{id}}
\newcommand{\Clop}{\operatorname{Clop}}
\newcommand{\eps}{\varepsilon}
\newcommand{\DR}{Deaconu--Renault}
\newcommand{\bibdoi}[1]{\href{https://doi.org/#1}{\nolinkurl{doi:#1}}}
\newcommand{\bibarxiv}[1]{\href{https://arxiv.org/abs/#1}{\nolinkurl{arXiv:#1}}}
\title[Partial action realizations of DR groupoids]{%
	Partial action realizations of Deaconu--Renault groupoids
	associated with closed local homeomorphisms}
\author[Yu Qiao]{Yu Qiao}
\address{School of Mathematics and Statistics, Shaanxi Normal University,
	Xi'an, 710119, Shaanxi, China}
\email{yqiao@snnu.edu.cn}

\author[Buqing Wang]{Buqing Wang}
\address{School of Mathematics and Statistics, Shaanxi Normal University,
	Xi'an, 710119, Shaanxi, China}
\email{wangbuqingmath@163.com}
\date{}
\begin{document}
\begin{abstract}
Let \(T:X\to X\) be a closed local homeomorphism of a second-countable
locally compact Hausdorff space.
We prove that its Deaconu--Renault groupoid admits a partial action
realization if and only if \(T\) is injective on every quasicomponent
of \(X\). When this holds, we construct a countable clopen partition
into injective branches and an explicit orthogonal semi-saturated
partial action of a countable free group with clopen domains.
The criterion covers proper local homeomorphisms and allows infinite
fibers over isolated points. For compact Hausdorff \(X\), we can drop
second countability, replace quasicomponents by connected components,
and use a finitely generated free group.
Two counterexamples show that injectivity on connected components
need not suffice even for proper maps and that closedness cannot be
omitted even when each fiber has at most three points.
\end{abstract}
\maketitle

\section{Introduction}

Let \(X\) be a locally compact Hausdorff space and \(T:X\to X\) a local
homeomorphism. Whenever two forward orbits meet, say
\(T^m(x)=T^n(y)\), the \DR{} groupoid \(G_T\)
\cite{Deaconu1995,Renault2000} records the pair \((x,y)\) and the
difference \(m-n\). Writing \(\N=\{0,1,2,\ldots\}\), we have
\begin{equation}\label{eq:intro:dr}
G_T=\{(x,m-n,y):x,y\in X,\ m,n\in\N,\ T^m(x)=T^n(y)\}.
\end{equation}
With its usual topology, \(G_T\) is an \'etale groupoid with unit
space \(X\) \cite[Lemma~3.1]{SW}. When \(T\) is a homeomorphism,
\(G_T\) is isomorphic to the transformation groupoid of the
\(\Z\)-action generated by \(T\), and its \(C^*\)-algebra is the usual
crossed product \(C_0(X)\rtimes\Z\) \cite{Renault1980,Williams2007}.

Even if \(T\) is not invertible, \(G_T\) may arise from a partial
group action. Consider the one-sided full shift
\(\sigma(x_0,x_1,\ldots)=(x_1,x_2,\ldots)\) on \(X=\{0,1\}^{\N}\).
The sets \(U_i=\{x\in X:x_0=i\}\), \(i=0,1\), form a clopen partition
of \(X\). The shift deletes the first symbol, while the inverse branch
\(\theta_i=(\sigma|_{U_i})^{-1}\) prepends \(i\) to a sequence.
Since \(\sigma\) is the path shift on the graph with one vertex and
two loops, it follows from \cite[Lemma~3.7]{Li2017} that these branches
generate a partial action of the free group \(\FF_2\) on \(X\) whose
transformation groupoid is isomorphic to \(G_\sigma\).

More generally, we say that \(G_T\) admits a \emph{partial action
realization} if \(G_T\cong\Gamma\ltimes_\theta X\) as topological
groupoids for some partial action \(\theta\) of a discrete group
\(\Gamma\) on \(X\). Let \(\alpha\) be the partial action on
\(C_0(X)\) induced by \(\theta\) \cite[Section~2]{ELQ2002}. The
reduced groupoid \(C^*\)-algebra then admits the partial crossed
product presentation \(C_r^*(G_T)\cong C_0(X)\rtimes_{\alpha,r}\Gamma\)
(see \cite[p.~2]{BK} and \cite[proof of Proposition~2.2]{Li2017}).
We can thus study noninvertible dynamical systems and their associated
groupoids and operator algebras through partial actions and partial
crossed products.

For compact totally disconnected \(X\), an argument of de Castro in
\cite[Theorem~2.2]{Steinberg2026} constructs a free group realization
from a finite clopen partition. Steinberg also explains how to obtain
such a realization in the locally compact totally disconnected case
when the domain of \(T\) is paracompact \cite[Remark~4.9]{Steinberg2026}.
Buss and Kranz \cite[Theorem~4.7]{BK} show that failure of injectivity
on a connected subset obstructs any partial action realization. For
example, the circle map \(z\mapsto z^2\) has two points in each fiber,
as does the full shift above, but its groupoid admits no partial action
realization \cite[Example~4.8]{BK}.

When does injectivity on every connected component suffice? We show
that it suffices for compact Hausdorff \(X\)
(Corollary~\ref{cor:compact}). On a noncompact space, even a proper
local homeomorphism can be injective on every connected component and
still have a groupoid with no partial action realization
(Example~\ref{ex:Connected}).

For any local homeomorphism of a locally compact Hausdorff space,
Theorem~\ref{thm:branches} shows that \(G_T\) admits a partial action
realization exactly when \(X\) has a clopen partition into sets on which
\(T\) is injective.
The \emph{quasicomponent} of \(x\) is the intersection of all its clopen
neighborhoods \cite[Section~6.1]{Engelking1989}, so it lies in the
member of any such partition containing \(x\). Our main theorem gives
the converse for closed local homeomorphisms of second-countable spaces.

\noindent\textbf{Theorem A.}
\emph{Let \(X\) be a second-countable locally compact Hausdorff space
and \(T:X\to X\) a closed local homeomorphism. The following are
equivalent.}
\begin{enumerate}
\item \(G_T\) admits a partial action realization.
\item \(X\) admits an at most countable clopen partition into sets
      on which \(T\) is injective.
\item \(T\) is injective on every quasicomponent of \(X\).
\end{enumerate}
\emph{When these conditions hold, \(G_T\) can be realized by an
orthogonal semi-saturated partial action of an at most countably
generated free group on \(X\), with all domains clopen.}
\medskip

The key step in proving Theorem~A is to pass from separating
points of a single fiber to finding a clopen neighborhood on
which \(T\) is injective. Closedness ensures that, for every
clopen \(A\subseteq X\), the set of points with exactly one
preimage in \(A\) is clopen (Lemma~\ref{lem:count}).

Example~\ref{ex:nonproper} shows that closedness cannot be
omitted, even when every fiber has at most three points.

Throughout, spaces are locally compact Hausdorff and groups are discrete.
We state all countability assumptions explicitly. Our local homeomorphisms
are defined on the whole space and need not be surjective.

\medskip
\noindent\textbf{Structure of the paper.}
Section~\ref{sec:branches} proves the clopen partition criterion and
constructs the partial action of a free group.
Section~\ref{sec:closed} proves \hyperref[thm:main]{Theorem~A}
and treats proper local homeomorphisms and compact spaces. In Section~\ref{sec:example},
we construct two counterexamples showing that in Theorem~A one cannot
replace quasicomponents by connected components or omit closedness.

\medskip
\noindent\textbf{AI Use Statement:}
This article was inspired by a discussion with Elmar Schrohe in a conference held in July 2026. 
During the preparation of this manuscript, the authors used
OpenAI Codex with the GPT-6 Astra model to assist with
exploring possible generalizations of the mathematical results,
developing and examining proofs, constructing and refining
counterexamples, and identifying relevant literature.
The tool was also used to assist with English translation,
language editing, and \LaTeX{} typesetting.
The authors take full responsibility for the mathematical
content, the correctness of the arguments, and the accuracy
of the references in this manuscript.

\section{Partial actions and injective branch partitions}\label{sec:branches}

In this section, we give a criterion for the Deaconu--Renault groupoid of a local
homeomorphism \(T:X\to X\) to admit a partial action realization.
We show that such a realization exists if and only if \(X\) has a
clopen partition on each member of which \(T\) is injective.
Given such a partition, we construct a realizing partial action
of a free group from the inverse branches of \(T\).

\begin{definition}[{\cite{SW}}]
An open bisection of an \'etale groupoid \(G\) is an open subset on
which both the range map \(r\) and the source map \(s\) are injective.
Their restrictions are then homeomorphisms onto open subsets of
\(G^{(0)}\).
The product $\gamma\eta$ is defined when $s(\gamma)=r(\eta)$.
\end{definition}

\begin{definition}[{\cite[Definition~5.1]{Exel2017}}]
A topological partial action of a group \(\Gamma\) on \(X\) consists of
open subsets \(D_g\subseteq X\) and homeomorphisms
\(\theta_g:D_{g^{-1}}\to D_g\), such that
\(\theta_e=\id_X\), \(D_e=X\), \(\theta_{g^{-1}}=\theta_g^{-1}\), and
\[
 \theta_g(D_{g^{-1}}\cap D_h)=D_g\cap D_{gh}.
\]
Moreover, \(\theta_g(\theta_h(x))=\theta_{gh}(x)\) whenever the
left-hand side is defined. Empty domains are allowed.
The associated partial transformation groupoid is
\[
 \Gamma\ltimes_\theta X=\{(g,x):x\in D_{g^{-1}}\},
\]
with the subspace topology from \(\Gamma\times X\), and operations
\[
 s(g,x)=x,\quad r(g,x)=\theta_g(x),\quad
 (g,\theta_h(x))(h,x)=(gh,x),\quad
 (g,x)^{-1}=(g^{-1},\theta_g(x)).
\]
See \cite[Section~2]{Li2017} for this construction.
\end{definition}

\begin{definition}[{\cite[Definition~2.4]{Renault2000}}]
Let \(T:X\to X\) be a local homeomorphism defined on all of \(X\).
Its \DR{} groupoid is
\[
 G_T=\{(x,m-n,y):m,n\in\N,\ T^m x=T^n y\}.
\]
Here \(r(x,k,y)=x\), \(s(x,k,y)=y\),
\[
 (x,k,y)(y,l,z)=(x,k+l,z),\qquad (x,k,y)^{-1}=(y,-k,x).
\]
The unit space is identified with \(X\) via \(x\mapsto(x,0,x)\).
The topology has a basis
\[
 Z(U,m,n,V)=
 \{(x,m-n,y):x\in U,\ y\in V,\ T^m x=T^n y\},
\]
where \(U,V\) are open and \(T^m|_U,T^n|_V\) are homeomorphisms onto
the same open set. By \cite[Lemma~3.1]{SW} applied to the \(\N\)-action
generated by \(T\), this topology makes \(G_T\) a locally compact
Hausdorff \'etale groupoid.
\end{definition}

\begin{definition}[{\cite[Theorem~3.9(3)]{dCK}}]
Let $G$ be a topological groupoid and let $\Gamma$ be a
discrete group. A continuous cocycle is a continuous map
$c:G\to\Gamma$ satisfying
\[
c(\gamma\eta)=c(\gamma)c(\eta)
\qquad\text{whenever }s(\gamma)=r(\eta).
\]
In the terminology of Buss and Kranz \cite[Definition~2.4]{BK},
the cocycle \(c\) is \emph{pure} if
\[
c^{-1}(e)=G^{(0)},
\]
where $e$ denotes the identity of $\Gamma$.
\end{definition}

\begin{theorem}[Pure-cocycle criterion]\label{thm:pure}
A locally compact Hausdorff \'etale groupoid admits a partial action
realization if and only if it admits a pure cocycle into a discrete group.
\end{theorem}
This criterion is due to de Castro and Kang
\cite[Theorem~3.9]{dCK} under their standing countability
assumptions. For the generality stated here, see Buss and Kranz
\cite[Theorem~2.3]{BK}. On a partial
transformation groupoid, the projection \((g,x)\mapsto g\) is a pure
cocycle. 
Conversely, if \(c:G\to\Gamma\) is pure, then each fiber
\(B_g=c^{-1}(g)\) is an open bisection. The resulting partial
action of \(\Gamma\) on \(G^{(0)}\) is given by
\[
\theta_g=r\circ(s|_{B_g})^{-1}:s(B_g)\to r(B_g),
\qquad g\in\Gamma.
\]

\Needspace{7\baselineskip}
For semi-saturation and orthogonality, we follow
\cite[Definition~4.9]{Exel2017} and \cite[Section~4]{dCK}, respectively.

\begin{definition}\label{def:free-action}
	Let $\mathbb F(A)$, also denoted by $\FF_A$, be the free group on a specified set $A$,
	and let
	\[
	\theta=
	\bigl(\{D_g\}_{g\in\mathbb F(A)},
	\{\theta_g:D_{g^{-1}}\to D_g\}_{g\in\mathbb F(A)}\bigr)
	\]
	be a topological partial action of $\mathbb F(A)$ on $X$.
	A word $\ell_1\cdots\ell_k$, with
	$\ell_j\in A\cup A^{-1}$, is called \emph{reduced} if
	$\ell_{j+1}\neq\ell_j^{-1}$ for every $1\leq j<k$.
	For $g\in\mathbb F(A)$, let $|g|$ denote the number of
	letters in its unique reduced representation, with the
	identity $e$ represented by the empty word and $|e|=0$.
		\begin{enumerate}
		\item
		The partial action $\theta$ is \emph{orthogonal} if
		\[
		D_a\cap D_b=\varnothing
		\qquad\text{for all distinct }a,b\in A.
		\]
		Thus, the ranges of the generating homeomorphisms are
		pairwise disjoint.
		
		\item
		The partial action $\theta$ is \emph{semi-saturated} if
		\[
		\theta_{gh}=\theta_g\circ\theta_h
		\qquad\text{whenever }|gh|=|g|+|h|.
		\]
		Here equality means equality of partial maps, including
		their domains. Explicitly, whenever $|gh|=|g|+|h|$,
		\[
		D_{(gh)^{-1}}
		=
		\{x\in D_{h^{-1}}:\theta_h(x)\in D_{g^{-1}}\},
		\]
		and
		\[
		\theta_{gh}(x)=\theta_g(\theta_h(x))
		\qquad\text{for every }x\in D_{(gh)^{-1}}.
		\]
	\end{enumerate}
\end{definition}

We now characterize partial action realizations of \(G_T\) in terms of
partitions of \(X\) into open sets on which \(T\) is injective.

\begin{theorem}\label{thm:branches}
Let \(T:X\to X\) be a local homeomorphism. The following are equivalent:
\begin{enumerate}
\item \(G_T\) admits a partial action realization.
\item There is a partition \(X=\bigsqcup_{a\in A}U_a\) into open sets
such that each \(T|_{U_a}\) is injective.
\item There exist a set \(A\) and an orthogonal semi-saturated
topological partial action \(\theta\) of the free group \(\FF_A\)
on \(X\) such that
\[
G_T \cong \FF_A\ltimes_\theta X
\]
as topological groupoids. The ranges \(D_a\) of the generating
maps \(\theta_a\) cover \(X\), and
\[
T|_{D_a}=\theta_a^{-1}\qquad\text{for every }a\in A.
\]
\end{enumerate}
\end{theorem}

\begin{proof}
Suppose (1) holds. By Theorem~\ref{thm:pure}, there is a pure
cocycle \(c:G_T\to\Gamma\). Following Buss and Kranz
\cite[proof of Theorem~4.7]{BK}, we consider the map \(x\mapsto c(x,1,Tx)\)
and take its level sets on all of \(X\). The map \(\eps(x)=(x,1,Tx)\)
is continuous since, on any open injectivity neighborhood \(U\),
it is the inverse of the range homeomorphism on
\(Z(U,1,0,T(U))\). Thus \(f=c\circ\eps\) is continuous.
Set \(A=f(X)\) and \(U_a=f^{-1}(a)\) for \(a\in A\).
Since \(f\) is continuous and \(\Gamma\) is discrete,
the sets \(U_a\) form a clopen partition of \(X\).
If \(x,y\in U_a\) and \(Tx=Ty\), then
\(\eps(x)\eps(y)^{-1}=(x,0,y)\) has cocycle value \(e\).
Purity gives \(x=y\), proving (2).

Assume (2). For each \(a\in A\), let \(\theta_a=(T|_{U_a})^{-1}:T(U_a)\to U_a\).
By \cite[Proposition~4.10]{Exel2017}, this family extends uniquely
to a semi-saturated partial action of \(\FF_A\) on \(X\).

For each reduced word \(g=\ell_1\cdots\ell_n\), semi-saturation gives
\[
\theta_g=\theta_{\ell_1}\circ\cdots\circ\theta_{\ell_n}.
\]
Each factor is a homeomorphism between open subsets of \(X\), so
\(\theta_g\) is also a homeomorphism between open subsets of \(X\).
Thus the partial action is topological.
Since the ranges \(U_a\) of the maps \(\theta_a\) are pairwise disjoint,
the partial action \(\theta\) is orthogonal. 
Since \(\theta_a^{-1}=T|_{U_a}\) and the sets \(U_a\) partition \(X\),
the local homeomorphism associated with \(\theta\) is \(T\).
By \cite[Theorem~9.6]{ES}, we obtain an isomorphism of topological
groupoids \(H:G_T\to\FF_A\ltimes_\theta X\). This proves (3).
Condition (3) implies (1) by definition.
\end{proof}

\begin{remark}[Explicit form of the isomorphism]\label{rem:explicit}
Let \(H:G_T\to\FF_A\ltimes_\theta X\) be the isomorphism from the proof
of Theorem~\ref{thm:branches}. For \(x\in U_a\), set \(\lambda(x)=a\)
and put
\[
 w_0(x)=e,\qquad w_m(x)=\lambda(x)\lambda(Tx)\cdots\lambda(T^{m-1}x)
 \quad(m\geq 1).
\]
By construction, \(H\) restricts to the identity on \(X\) and sends
\(\eps(x)=(x,1,Tx)\) to
\((\lambda(x),Tx)\), since \(\theta_{\lambda(x)}(Tx)=x\).
Let \(\pi:\FF_A\ltimes_\theta X\to\FF_A\) be the projection
\(\pi(g,y)=g\), and set \(c=\pi\circ H\). Then \(c\) is a pure
cocycle. Since \(H(\eps(x))=(\lambda(x),Tx)\), we have
\(c(\eps(x))=\lambda(x)\).

For \(m\geq 1\), multiplication in \(G_T\) gives
\[
(x,m,T^m x)
=\eps(x)\,\eps(Tx)\cdots\eps(T^{m-1}x).
\]
Applying \(c\) to this identity yields
\[
c(x,m,T^m x)
=\lambda(x)\lambda(Tx)\cdots\lambda(T^{m-1}x)
=w_m(x).
\]
 If \(z=T^m x=T^n y\), then
\((x,m-n,y)=(x,m,z)(y,n,z)^{-1}\), giving
\begin{equation}\label{eq:cocycle}
 c(x,m-n,y)=w_m(x)w_n(y)^{-1},\qquad
 H(x,m-n,y)=\bigl(c(x,m-n,y),y\bigr).
\end{equation}
\end{remark}

\begin{remark}\label{rem:clopen-domains}
The open partition of $X$ appearing in Theorem~\ref{thm:branches}
consists of clopen sets. If $X$ is second countable,
this partition has at most countably many nonempty
members. If $X$ is compact, it has only finitely many
nonempty members.

If \(T\) is closed, then each \(T(U_a)\) is clopen, since \(T\) is also
open. Thus the generators and their inverses act between clopen sets.
By semi-saturation, each reduced word acts by a finite composition of
these maps, which again has clopen domain and range.
\end{remark}

\begin{proposition}\label{prop:countable}
If \(X\) is second countable, the conditions of
Theorem~\ref{thm:branches} are equivalent to every point having a
clopen neighborhood on which \(T\) is injective.
\end{proposition}
\begin{proof}
For each \(x\in X\), the unique member of the partition containing
\(x\) is a clopen neighborhood of \(x\) on which \(T\) is injective.

Conversely, for each \(x\in X\), choose a clopen neighborhood \(W_x\)
of \(x\) on which \(T\) is injective. The family
\(\{W_x:x\in X\}\) is an open cover of \(X\). Since \(X\) is second
countable, this cover has a countable subcover, which we denote by
\(V_1,V_2,\ldots\). The sets
\[
 U_n=V_n\setminus\bigcup_{j<n}V_j
\]
are clopen, disjoint, and cover \(X\). They inherit injectivity from
\(V_n\). Omit the empty members.
\end{proof}

\section{Closed local homeomorphisms and the quasicomponent criterion}
\label{sec:closed}

In this section, we seek further criteria for \(G_T\) to admit a partial action
realization. Theorem~\ref{thm:branches} gives a necessary condition:
since every clopen set is a union of quasicomponents, \(T\) must be
injective on each quasicomponent of \(X\). We show that this condition
is also sufficient when \(X\) is second countable and \(T\) is a
closed local homeomorphism.

\begin{definition}[{\cite[Chapters~2 and~4]{Lee2011}}]
A continuous map \(p:E\to Y\) is \emph{closed} if \(p(F)\) is closed
in \(Y\) for every closed subset \(F\subseteq E\). It is
\emph{proper} if \(p^{-1}(K)\) is compact for every compact subset
\(K\subseteq Y\).
\end{definition}

\begin{definition}[{\cite[Section~6.1]{Engelking1989}}]
The \emph{connected component} \(C_E(x)\) of a point \(x\in E\) is
the maximal connected subset containing \(x\).
The \emph{quasicomponent} \(Q_E(x)\) is the intersection of all clopen
neighborhoods of \(x\). Writing \(\Clop(E)\)
for the family of subsets of \(E\) that are both open and closed, we have
\[
 Q_E(x)=\bigcap\{A\in\Clop(E):x\in A\}.
\]
\end{definition}

A connected set meeting a clopen set is contained in it, so
\(C_E(x)\subseteq Q_E(x)\). Every continuous map to a discrete space
is constant on each quasicomponent.

\begin{lemma}\label{lem:compact}
	In a compact Hausdorff space \(E\), \(C_E(x)=Q_E(x)\) for every \(x\in E\).
\end{lemma}
\begin{proof}
For a detailed proof, see \cite[Lemma~1.4.4]{Engelking1978}.
\end{proof}

We abbreviate \(p^{-1}(\{y\})\) as \(p^{-1}(y)\). Closed local
homeomorphisms can have infinite fibers, but, under the countability
assumptions below, such fibers occur only over isolated points.
This finiteness assertion also follows from Vain\v{s}tein's lemma
\cite[Lemma~1.12.9]{Engelking1978} applied to the closed surjection
\(p:E\to p(E)\) between metrizable spaces. Indeed, the fiber over a
nonisolated point of \(p(E)\) has empty interior because \(p\) is open.
It therefore equals its compact boundary and, being discrete, is finite.
We give a direct proof below.

\begin{lemma}\label{lem:closed-fibers}
Let \(p:E\to Y\) be a closed local homeomorphism between
second-countable locally compact Hausdorff spaces. If \(y\in Y\)
is nonisolated, then \(p^{-1}(y)\) is finite. If \(y\) is isolated,
then every point of \(p^{-1}(y)\) is isolated in \(E\).
\end{lemma}

\begin{proof}
Choose a countable cover \((W_j)_{j\geq1}\) of \(E\) by relatively
compact open sets and put
\[
 K_n=\bigcup_{j=1}^n\overline{W_j}.
\]
The sets \(K_n\) are compact and increasing, and their interiors cover \(E\).
Fix a nonisolated point
\(y\in Y\). The fiber \(F=p^{-1}(y)\) is closed and discrete, so
\(F\cap K_n\) is compact and discrete, hence finite.

Suppose that \(F\) is infinite. Choose \(x_n\in F\setminus K_n\)
and an open neighborhood \(O_n\subseteq E\setminus K_n\) of \(x_n\)
such that \(p|_{O_n}\) is a homeomorphism onto an open neighborhood
of \(y\). Let \((B_n)\) be a decreasing countable neighborhood base
at \(y\). Since \(y\) is nonisolated, we can choose
\[
 y_n\in(B_n\cap p(O_n))\setminus\{y\},\qquad
 z_n=(p|_{O_n})^{-1}(y_n).
\]
Then \(y_n\to y\), whereas \(z_n\notin K_n\). Each point of \(E\)
belongs to some \(\operatorname{int}(K_m)\), which contains no \(z_n\)
with \(n\ge m\). Thus the singletons \(\{z_n\}\) form a locally finite
family of closed sets, so their union \(D=\{z_n:n\geq1\}\) is closed in \(E\).
But \(p(D)=\{y_n:n\geq1\}\) does not contain its limit point \(y\),
contradicting closedness of \(p\). Hence \(F\) is finite.

If \(y\) is isolated and \(x\in p^{-1}(y)\), choose an open
injectivity neighborhood \(O\) of \(x\). Then
\(\{x\}=O\cap p^{-1}(\{y\})\) is open, hence \(x\) is isolated.
\end{proof}

\begin{lemma}\label{lem:count}
Let \(p:E\to Y\) be a closed local homeomorphism and let
\(A\in\Clop(E)\). Then
\[
 S_A=\{y\in Y:\#(A\cap p^{-1}(y))=1\}
\]
is clopen in \(Y\).
Here \(\#(A\cap p^{-1}(y))\) denotes the cardinality of a set \((A\cap p^{-1}(y))\).
\end{lemma}
\begin{proof}
Let \(y\in S_A\), and write \(A\cap p^{-1}(y)=\{x\}\).
Choose an open set \(O\) with \(x\in O\subseteq A\) on which
\(p\) is injective. Since \(p\) is open and \(A\setminus O\)
is closed in \(E\), the set
\[
 p(O)\setminus p(A\setminus O)
\]
is an open neighborhood of \(y\) contained in \(S_A\). Hence
\(S_A\) is open.

To show that \(Y\setminus S_A\) is open, fix \(y\notin S_A\).
If \(A\cap p^{-1}(y)=\varnothing\), then \(y\notin p(A)\).
Since \(A\) is closed and \(p\) is a closed map, \(Y\setminus p(A)\)
is an open neighborhood of \(y\) contained in \(Y\setminus S_A\).
If \(y\) has at least two distinct preimages in \(A\),
choose disjoint open neighborhoods \(O_1,O_2\subseteq A\) of two
of them. The open neighborhood \(p(O_1)\cap p(O_2)\) of \(y\)
consists of points with at least two preimages in \(A\).
Thus \(Y\setminus S_A\) is open as well.
\end{proof}

\begin{lemma}\label{lem:separate}
Let \(p:E\to Y\) be a map that is injective on every
quasicomponent of \(E\). If \(p^{-1}(p(x))\) is finite, there
is a clopen set \(A\) containing \(x\) such that
\(A\cap p^{-1}(p(x))=\{x\}\).
\end{lemma}
\begin{proof}
Write \(p^{-1}(p(x))=\{x,x_1,\ldots,x_r\}\). Each \(x_i\)
lies outside \(Q_E(x)\), so there is a clopen set \(A_i\)
containing \(x\) but excluding \(x_i\). Take
\(A=\bigcap_{i=1}^r A_i\), with \(A=E\) if \(r=0\).
\end{proof}

\begin{samepage}
\begin{theorem}\label{thm:main}
Let \(X\) be second-countable locally compact Hausdorff, and let
\(T:X\to X\) be a closed local homeomorphism. The following are equivalent:
\begin{enumerate}
\item \(G_T\) admits a partial action realization.
\item \(X\) admits an at most countable clopen partition into sets
on which \(T\) is injective.
\item \(T\) is injective on every quasicomponent of \(X\).
\end{enumerate}
When these conditions hold, the realization can be chosen to be an
orthogonal semi-saturated partial action of an at most countably
generated free group, with all domains clopen.
\end{theorem}
\end{samepage}
\begin{proof}
The equivalence of (1) and (2) follows from
Theorem~\ref{thm:branches}: a family of pairwise disjoint nonempty
open subsets of a second-countable space is at most countable.
If (2) holds and \(x\in U_a\), then \(Q_X(x)\subseteq U_a\),
so (3) follows.

Assume (3). We construct a clopen injectivity neighborhood of every
\(x\in X\). Put \(y=T(x)\). If \(y\) is isolated,
Lemma~\ref{lem:closed-fibers} shows that \(x\) is isolated as well;
the singleton \(\{x\}\) is therefore the required clopen neighborhood.

If \(y\) is nonisolated, Lemma~\ref{lem:closed-fibers} gives a
finite fiber \(T^{-1}(y)\). Lemma~\ref{lem:separate} supplies a
clopen set \(A\) such that \(A\cap T^{-1}(y)=\{x\}\).
By Lemma~\ref{lem:count}, the set
\[
 S_A=\{t\in X:\#(A\cap T^{-1}(t))=1\}
\]
is clopen and contains \(y\). Consequently,
\[
 U_x=A\cap T^{-1}(S_A)
\]
is a clopen neighborhood of \(x\). If \(u,v\in U_x\) and
\(T(u)=T(v)=t\), then both lie in the singleton
\(A\cap T^{-1}(t)\), so \(u=v\). Thus \(T|_{U_x}\) is injective.
Proposition~\ref{prop:countable} now gives (2).

Since \(T\) is closed, Remark~\ref{rem:clopen-domains} shows that
every domain of the action constructed in Theorem~\ref{thm:branches}
is clopen.
\end{proof}

\begin{corollary}\label{cor:proper}
	The conclusions of Theorem~\ref{thm:main} remain valid when
	\(T\) is assumed to be proper instead of closed.
\end{corollary}
\begin{proof}
A proper continuous map between locally compact Hausdorff spaces
is closed. Indeed, let \(F\subseteq X\) be closed and let
\(y\notin T(F)\). Choose a compact neighborhood \(K\) of \(y\).
Then \(H=F\cap T^{-1}(K)\) is compact, and \(T(H)\) is closed
in \(X\). The open neighborhood
\(\operatorname{int}(K)\setminus T(H)\) of \(y\) misses \(T(F)\).
Thus \(T(F)\) is closed, and Theorem~\ref{thm:main} applies.
\end{proof}

\begin{remark}\label{rem:proper}
	In the setting of Theorem~\ref{thm:main}, closedness is strictly
	weaker than properness. For example, the constant map \(T(n)=0\)
	on the discrete space \(\mathbb Z\) is a closed local homeomorphism,
	but it is not proper.
\end{remark}

In the compact Hausdorff case, the second-countability assumption
in Theorem~\ref{thm:main} can be dropped.

\begin{corollary}\label{cor:compact}
Let \(X\) be compact Hausdorff and \(T:X\to X\) a local
homeomorphism. The following are equivalent:
\begin{enumerate}
\item \(G_T\) admits a partial action realization.
\item \(X\) has a finite clopen partition into \(T\)-injective sets.
\item \(T\) is injective on every connected component of \(X\).
\end{enumerate}
When these conditions hold, the realization can be chosen to be an orthogonal
semi-saturated partial action of a finitely generated free group,
with all domains clopen.
\end{corollary}
\begin{proof}
Since \(X\) is compact Hausdorff, \(T\) is closed and each of its
fibers is compact. Local injectivity makes each fiber discrete,
so every fiber is finite. Lemma~\ref{lem:compact} identifies connected
components with quasicomponents. The equivalence of (1) and (2)
follows from Theorem~\ref{thm:branches} and compactness. Every
connected component is contained in whichever clopen partition
member it meets, so (2) implies (3).

Assume (3). For each \(x\in X\), the finiteness of \(T^{-1}(T(x))\)
and Lemma~\ref{lem:separate} give a clopen set \(A\) meeting this
fiber only at \(x\). Lemma~\ref{lem:count} then shows that
\(A\cap T^{-1}(S_A)\) is a clopen injectivity neighborhood of
\(x\), exactly as in the proof of Theorem~\ref{thm:main}.
Neither of these two lemmas requires second countability.
Compactness gives a finite subcover by such neighborhoods.
Taking successive differences gives (2). The last assertion
follows from Theorem~\ref{thm:branches} and Remark~\ref{rem:clopen-domains}.
\end{proof}

\begin{proposition}\label{prop:minimal-partition}
	Let \(X\) be a nonempty compact Hausdorff space and let
	\(T:X\to X\) be a local homeomorphism that is injective on
	each connected component of \(X\).
	Then the minimum number of members in a clopen partition of
	\(X\) into \(T\)-injective sets is
	\[
	d=\max_{y\in X}\#T^{-1}(y).
	\]
\end{proposition}

\begin{proof}
	By Corollary~\ref{cor:compact}, there exists a finite clopen
	partition
	\[
	X=\bigsqcup_{i=1}^{m}U_i
	\]
	such that \(T|_{U_i}\) is injective for each \(i\).
	Since every fiber of \(T\) meets each \(U_i\) in at most
	one point, we have \(d\leq m\). In particular, every such
	partition has at least \(d\) members.
	
	Conversely, for \(x\in U_i\), define
	\[
	r(x)=1+\#\{j<i:T(x)\in T(U_j)\}.
	\]
	Since \(T\) is both open and closed, each \(T(U_j)\) is clopen.
	Thus \(r\) is locally constant on each \(U_i\), and hence on
	\(X\).
	
	For each \(y\in T(X)\), write
	\[
	T^{-1}(y)=\{x_1,\ldots,x_k\},
	\]
	where \(x_j\in U_{i_j}\) and
	\(i_1<\cdots<i_k\).
	By construction, \(r(x_j)=j\) for \(1\leq j\leq k\).
	Hence \(r\) takes distinct values on each fiber of \(T\).
	
	For \(1\leq j\leq d\), put
	\[
	V_j=r^{-1}(\{j\}).
	\]
	The sets \(V_j\) are clopen, pairwise disjoint, and cover
	\(X\). Moreover, \(T|_{V_j}\) is injective for every \(j\).
	Since some fiber has exactly \(d\) points, each \(V_j\)
	is nonempty. Therefore
	\[
	X=\bigsqcup_{j=1}^{d}V_j
	\]
	is a clopen partition into \(d\) \(T\)-injective sets,
	as required.
\end{proof}

\section{Two counterexamples}
\label{sec:example}
In this section, we construct two counterexamples.
The first example shows that injectivity on connected components cannot
replace injectivity on quasicomponents in Theorem~\ref{thm:main}, even
for a proper local homeomorphism. In the second, injectivity on every
quasicomponent holds, but the map is no longer closed. In both cases
we apply Theorem~\ref{thm:branches} by exhibiting a point with no
clopen neighborhood on which the map is injective.

Set
\[
 K=\{0\}\cup\{\pm1/n:n\geq1\},\qquad
 Z=(K\times[-1,1])\setminus\{(0,0)\}.
\]
For \(s\in K\setminus\{0\}\), put \(C_s=\{s\}\times[-1,1]\), and write
\[
 C_0^+=\{0\}\times(0,1],\qquad C_0^-=\{0\}\times[-1,0),\qquad
 p_\pm=(0,\pm1/2).
\]
The involution \(\tau(s,t)=(-s,-t)\) acts freely on \(Z\).
Let \(q_0:Z\to Y=Z/\langle\tau\rangle\) be the quotient map.

\begin{lemma}\label{lem:quotient}
The spaces \(Z\) and \(Y\) are second-countable, locally compact and
Hausdorff, and \(q_0\) is a proper, closed local homeomorphism.
The connected components of \(Z\) are the intervals \(C_s\) for
\(s\ne0\) and the two half-intervals \(C_0^+,C_0^-\). Moreover,
\begin{equation}\label{eq:centralQ}
 Q_Z(p_+)=Q_Z(p_-)=C_0^+\cup C_0^-.
\end{equation}
\end{lemma}
\begin{proof}
The space \(Z\) is open in the compact metrizable space \(K\times[-1,1]\).
Since \(q_0^{-1}(q_0(A))=A\cup\tau(A)\) for every \(A\subseteq Z\),
the quotient map is both open and closed. 
Distinct orbits are disjoint
finite sets, so they have disjoint open neighborhoods in \(Z\).
Intersecting each neighborhood with its translate gives disjoint
invariant open neighborhoods, whose images separate the orbits in \(Y\).
For each \(z\in Z\), choose an open neighborhood \(U\) of \(z\) disjoint
from \(\tau(U)\). Both \(U\) and \(\tau(U)\) map homeomorphically onto
\(q_0(U)\). 
Every point of \(Y\) has an open neighborhood homeomorphic to an open subset of \(Z\), so \(Y\) is locally compact. 
As a subspace of \(\mathbb{R}^2\), \(Z\) is second-countable.
Since \(q_0\) is open and surjective, the images of the members of a countable base for \(Z\) form a countable base for \(Y\).
Finally, \(q_0\) is
proper because it is closed and each of its fibers consists of two points.

Let \(\pi:Z\to K\) be the first-coordinate projection.
Projection onto the totally disconnected space \(K\) sends every
nonempty connected subset of \(Z\) to a point. The vertical fibers therefore
give the stated components, with the central fiber split at \(t=0\).

Let \(H\) be a clopen neighborhood of \(p_+\). For all sufficiently large \(n\), we have \((1/n,1/2)\in H\).
Thus \(H\cap C_{1/n}\) is a nonempty clopen subset of the connected
interval \(C_{1/n}\), so \(C_{1/n}\subseteq H\). In particular, \((1/n,-1/2)\in H\) eventually,
so \(p_-\in H\) by closedness. Similarly, every clopen neighborhood of \(p_-\) contains \(p_+\).
Since \(H\) is clopen in \(Z\), the intersection \(H\cap C_0^+\)
is clopen in \(C_0^+\). This intersection contains \(p_+\), so
connectedness of \(C_0^+\) gives \(C_0^+\subseteq H\). The same
argument with \(p_-\) gives \(C_0^-\subseteq H\). Taking the
intersection over all such neighborhoods yields
\[
C_0^+\cup C_0^-\subseteq Q_Z(p_\pm).
\]

For the reverse inclusion, each \(s\in K\setminus\{0\}\) is isolated in \(K\), and
\(\{s\}\) is closed since \(K\) is Hausdorff. Thus \(\{s\}\) is
clopen in \(K\), and \(C_s=\pi^{-1}(\{s\})\) is clopen in \(Z\).
Since both \(p_+\) and \(p_-\) have first coordinate zero,
\(Z\setminus C_s\) is a clopen neighborhood of both points. Hence
\[
Q_Z(p_\pm)
\subseteq \bigcap_{s\in K\setminus\{0\}}(Z\setminus C_s)
= C_0^+\cup C_0^-.
\]
\end{proof}

Both examples use the following construction. Given a local
homeomorphism \(p:L\to Y\), let \(X=L\sqcup Y\) be the topological
disjoint union and define \(T:X\to X\) by
\[
T(x)=
\begin{cases}
p(x), & x\in L,\\
x,    & x\in Y.
\end{cases}
\]
By the definition of the disjoint union topology, \(L\) and \(Y\)
are open in \(X\). On \(L\), the map \(T\) agrees with the local
homeomorphism \(p\), and on \(Y\) it is the identity. Thus
\(T:X\to X\) is a local homeomorphism.

Since each of \(L\) and \(Y\) is the complement of the other, both
are also closed in \(X\). Hence the connected components of \(X\)
are precisely the connected components of \(L\) together with those
of \(Y\). The same holds for quasicomponents.

For closed \(F\subseteq X\) and compact \(M\subseteq X\),
\[
 T(F)=p(F\cap L)\cup(F\cap Y),\qquad
 T^{-1}(M)=p^{-1}(M\cap Y)\sqcup(M\cap Y).
\]
Thus \(T\) is closed exactly when \(p\) is closed, and \(T\) is proper
whenever \(p\) is proper.

\begin{example}[Connected components do not suffice]\label{ex:Connected}
Applying the preceding construction with \(L=Z\) and \(p=q_0\),
we obtain a self-map \(T_0\) of \(X_0=Z\sqcup Y\) given by
\[
T_0|_Z=q_0
\qquad\text{and}\qquad
T_0|_Y=\id_Y.
\]

Then \(T_0\) is a proper, closed local homeomorphism of a second-countable
locally compact Hausdorff space. It is injective on each connected
component, but \(G_{T_0}\) admits no partial action realization.
\end{example}
\begin{proof}
The topological properties follow from Lemma~\ref{lem:quotient} and the
construction above.  \(q_0\) is injective
on each connected component of \(Z\), and \(T_0\) is the identity on \(Y\).
Yet every clopen neighborhood of \(p_+\) in \(X_0\) contains \(p_-\)
by~\eqref{eq:centralQ}, and \(T_0(p_+)=T_0(p_-)\). Thus the member containing \(p_+\) in any
clopen partition of \(X_0\) contains two points with the same image.
The conclusion follows from Theorem~\ref{thm:branches}.
\end{proof}

For the second example, let \(E=Z\setminus C_0^-\) and consider
the restriction \(q=q_0|_E:E\to Y\).
Since \(C_0^-=Z\cap(\{0\}\times[-1,0])\) is closed in \(Z\), the
set \(E\) is open and \(q\) is again a local homeomorphism.
Removing \(C_0^-\) removes the point \(p_-\) that had the same image
as \(p_+\) in Example~\ref{ex:Connected}. The paired intervals
\(C_{1/n}\) and \(C_{-1/n}\) still force distinct points with the
same image into every clopen neighborhood of \(p_+\).

\begin{example}[Closedness cannot be omitted]\label{ex:nonproper}
Let \(T_1\) be the self-map of \(X_1=E\sqcup Y\) obtained from \(q\).
\[
T_1|_E=q
\qquad\text{and}\qquad
T_1|_Y=\id_Y.
\]
Then \(T_1\) is a nonclosed local homeomorphism of a second-countable
locally compact Hausdorff space, with at most three points in each
fiber. It is injective on every quasicomponent, but \(G_{T_1}\) admits
no partial action realization.
\end{example}
\begin{proof}
Each \(C_s\) with \(s\ne0\) is connected and clopen in \(E\), so it is
a quasicomponent. The remaining set \(C_0^+\) is connected and equals
the intersection of the clopen sets \(E\setminus C_s\) for \(s\ne0\),
so it too is a quasicomponent. The map \(q\) is injective on each
of these sets, and \(T_1|_Y=\id_Y\). Every fiber of \(T_1\) has at most three points.

Put \(u_n=(1/n,1/2)\) and \(v_n=(-1/n,-1/2)\).
Let \(D=\{v_n:n\ge1\}\). The closure
of \(D\) in \(Z\) is \(D\cup\{p_-\}\). As \(p_-\notin E\), it
follows that \(D\) is closed in \(E\). But
\(q(v_n)=q(u_n)\to q(p_+)\), and
\(q(p_+)\notin q(D)\). Hence \(q(D)\) is not closed in \(Y\).
\(T_1\) is not a
closed map.

Finally, let \(H\) be any clopen neighborhood of \(p_+\) in \(E\).
Both \((1/n,1/2)\) and \((-1/n,1/2)\) converge to \(p_+\), so
the neighborhood \(H\) contains both points for all sufficiently
large \(n\). For each such \(n\), the intersections \(H\cap C_{1/n}\)
and \(H\cap C_{-1/n}\) are nonempty and clopen. So
\[
C_{1/n}\cup C_{-1/n}\subseteq H.
\]
For each such \(n\), the sets \(C_{1/n}\) and \(C_{-1/n}\) contain
\(u_n\) and \(v_n\), respectively. Thus \(H\) contains two distinct
points \(u_n\) and \(v_n\) with \(q(u_n)=q(v_n)\), so \(q|_H\)
is not injective.
A clopen \(T_1\)-injective partition of \(X_1\) would, on restriction
to \(E\), give a clopen \(q\)-injective neighborhood of \(p_+\).
By Theorem~\ref{thm:branches}, \(G_{T_1}\) has no partial action
realization.
\end{proof}


\begin{thebibliography}{99}

\bibitem{BK}
A.~Buss and J.~Kranz.
On groupoids beyond partial actions, inner amenability, and models for
Kirchberg algebras. 2026. Preprint. \bibarxiv{2604.17921v2}.

\bibitem{Deaconu1995}
V.~Deaconu.
Groupoids associated with endomorphisms.
\emph{Trans. Amer. Math. Soc.}, 347(5):1779--1786, 1995.

\bibitem{dCK}
G.~G.~de Castro and E.~J.~Kang.
A categorical interpretation of continuous orbit equivalence for partial
dynamical systems.
\emph{Bull. Lond. Math. Soc.}, 57(12):3637--3656, 2025.

\bibitem{Engelking1978}
R.~Engelking.
\emph{Dimension Theory}.
North-Holland, Amsterdam, and PWN, Warsaw, 1978.

\bibitem{Engelking1989}
R.~Engelking.
\emph{General topology}, volume~6 of \emph{Sigma Series in Pure Mathematics}.
Heldermann Verlag, Berlin, revised and completed edition, 1989.

\bibitem{Exel2017}
R.~Exel.
\emph{Partial dynamical systems, Fell bundles and applications}, volume~224
of \emph{Mathematical Surveys and Monographs}.
American Mathematical Society, Providence, RI, 2017.

\bibitem{ELQ2002}
R.~Exel, M.~Laca, and J.~Quigg.
Partial dynamical systems and $C^*$-algebras generated by partial isometries.
\emph{J. Operator Theory}, 47(1):169--186, 2002.

\bibitem{ES}
R.~Exel and B.~Steinberg.
Subshift semigroups. 2019. Preprint. \bibarxiv{1908.08315v1}.

\bibitem{Lee2011}
J.~M.~Lee.
\emph{Introduction to topological manifolds}, volume~202 of
\emph{Graduate Texts in Mathematics}.
Springer, New York, second edition, 2011.

\bibitem{Li2017}
X.~Li.
Partial transformation groupoids attached to graphs and semigroups.
\emph{Int. Math. Res. Not. IMRN}, (17):5233--5259, 2017.

\bibitem{Renault1980}
J.~Renault.
\emph{A groupoid approach to $C^*$-algebras}, volume~793 of
\emph{Lecture Notes in Mathematics}.
Springer, Berlin, 1980.

\bibitem{Renault2000}
J.~Renault.
Cuntz-like algebras.
In \emph{Operator theoretical methods (Timi\c{s}oara, 1998)},
pages 371--386. Theta Foundation, Bucharest, 2000. 

\bibitem{SW}
A.~Sims and D.~P.~Williams.
The primitive ideals of some \'{e}tale groupoid $C^*$-algebras.
\emph{Algebr. Represent. Theory}, 19(2):255--276, 2016.

\bibitem{Steinberg2026}
B.~Steinberg.
Partial actions of free groups and groupoid homology.
\emph{J. Aust. Math. Soc.}, pages 1--16, 2026.
Published online 4 September 2026.

\bibitem{Williams2007}
D.~P.~Williams.
\emph{Crossed products of $C^*$-algebras}, volume~134 of
\emph{Mathematical Surveys and Monographs}.
American Mathematical Society, Providence, RI, 2007.

\end{thebibliography}
\end{document}